\documentclass[11pt,a4paper]{amsart}
\usepackage[T1]{fontenc}
\usepackage{lmodern,amssymb,amsmath,microtype}
\usepackage[margin=30mm]{geometry}
\usepackage[hidelinks]{hyperref}
\newtheorem{theorem}{Theorem}
\newtheorem{lemma}{Lemma}
\newtheorem{proposition}{Proposition}
\newtheorem{corollary}{Corollary}
\theoremstyle{definition}\newtheorem{example}{Example}
\newtheorem{remark}{Remark}
\newcommand{\so}{\mathfrak{so}}
\newcommand{\hh}{\mathfrak{l}}
\newcommand{\Hol}{\operatorname{Hol}}
\newcommand{\hol}{\operatorname{hol}}
\newcommand{\Ric}{\operatorname{Ric}}
\newcommand{\grad}{\operatorname{grad}}
\newcommand{\End}{\operatorname{End}}

\newcommand{\R}{\mathbb R}

\newcommand{\D}{\nabla^G}
\newcommand{\RR}{R^G}
\newcommand{\diag}{\operatorname{diag}}
\newcommand{\N}{\mathcal N}
\newcommand{\K}{\mathcal K}
\newcommand{\sfix}{\mathfrak{s}_0}
\newcommand{\kk}{\mathfrak k}
\newcommand{\MM}{\mathcal M}
\newcommand{\PP}{\mathcal P}

\hypersetup{pdftitle={Holonomy of tangent bundles with weighted Sasaki metrics}}
\title[Holonomy of tangent bundles with weighted Sasaki metrics]{Holonomy of tangent bundles\\
with weighted Sasaki metrics}

\author{Hamou Mohammed Dida}
\address{Department of Mathematics, Dr.~Moulay Tahar University of Sa\"ida,
Sa\"ida, Algeria}
\email{hamoumohammeddida@gmail.com}

\author{Abdelhalim Azzouz}
\address{Department of Mathematics, University Salhi Ahmed,
Na\^ama, Algeria}
\email{azzouz.abdelhalim@cuniv-naama.dz}
\author{Kouider Djerfi}
\address{Department of Mathematics, Dr.~Moulay Tahar University of Sa\"ida,
Sa\"ida, Algeria}
\email{djorfik@gmail.com}
\thanks{Corresponding author: Hamou Mohammed Dida.}

\date{}
\begin{document}
\begin{abstract}
We determine the common kernel of the mixed blocks in the
restricted holonomy algebra of a weighted Sasaki metric.
Let $g$ define the horizontal distribution on $TM$, let $h$ be
the induced metric on the zero section and write $w^2g$ for the
vertical metric. The largest $h$-parallel subbundle tangent to
the levels of $w$ and contained in the curvature nullity of $g$
lies in the common kernel. We characterize exactly when the kernel
is larger. It then gains one dimension, and the $h$-gradients of
$w$ transported to a common point span a totally isotropic subspace
of the curvature nullity. Following the kernel along a fibre gives
the criterion. We also obtain radial generators of degree at most
three and show that the cubic terms can be indispensable. We
compute the entire algebra if the gradient is non-null somewhere
or if $g$ is flat. In either case every linear map from the
horizontal quotient by the common kernel to the vertical space
occurs as a mixed block. On a curved product with nonconstant $w$,
the mixed blocks instead form a ten-dimensional subspace of the
eighteen-dimensional space of such maps. We also give criteria for
flatness, decomposability and local symmetry.
\end{abstract}
\maketitle
\section{Introduction}
Consider the Euclidean half-space $x_1>0$, with the Euclidean metric
on the horizontal space and the vertical metric multiplied by
$x_1^2$. Every mixed curvature operator vanishes along the zero
section, and yet the restricted holonomy is $\mathrm{SO}(n+1)$, its
Lie algebra containing $n$ independent mixed directions. They appear
as soon as curvature is transported a short distance along a fibre.
How much of the holonomy of a weighted tangent bundle can one
read from the zero section?

A second difficulty arises in indefinite signature. A horizontal vector may be
annihilated by every mixed block of the holonomy algebra, even
though the vertical weight varies in that direction.
Theorem~\ref{kernel} tells us exactly when this happens. In
Proposition~\ref{deficit} the direction in question is simply
$\partial_{u_1}$ and the square root of the vertical weight is
$u_1+u_2^2$.

Let $(M,g)$ be a connected pseudo-Riemannian manifold of dimension
$n\ge2$. Write $D$ for its Levi-Civita connection and $X^h,X^v$
for the corresponding horizontal and vertical lifts. Given two
smooth positive functions $f_1,f_2$ on $M$, put $h=f_1g$ and
$w=\sqrt{f_2}$. We study the metric $G$ on $TM$ defined by
\begin{equation}\label{def}
 G(X^h,Y^h)=h(X,Y),\quad G(X^h,Y^v)=0,\quad
 G(X^v,Y^v)=w^2 g(X,Y).
\end{equation}
Throughout, the superscript $h$ denotes the horizontal lift defined
by $D$, including when $h$ varies conformally. We write $\nabla$ for
the Levi-Civita connection of $h$ and $R$ for the curvature of $D$.

Two connections enter the problem. The zero section carries
$\nabla$, while its normal bundle, after scaling, carries $D$.
Changing the base metric in the definition of the horizontal lift
would change the metric on $TM$ \cite[Sections 1 and 2.4]{AlH}.
To describe what survives of the base holonomy, put
\[
 \K_q=\{Z\in T_qM:dw_q(Z)=0,\ R(X,Z)=0\ \text{for all }X\in T_qM\}.
\]
By pair symmetry the curvature condition means that $R(X,Y)Z=0$
for all $X,Y$. The dimension of $\K_q$ may vary. Define
\begin{equation}\label{core}
 \N_p=\bigcap_{\gamma:p\to q}(\tau^h_\gamma)^{-1}\K_q ,
\end{equation}
where $q$ varies over $M$ and $\tau^h$ is transport for $\nabla$
along piecewise smooth paths. Concatenation and reversal of paths
give $\tau^h_\eta\N_p=\N_{p'}$ for every path $\eta:p\to p'$.
Local smooth families of paths then give smooth local frames.
Thus $\N$ is the largest $\nabla$-parallel subbundle contained in $\K$.

At $(p,0)$ write $E=T_pM$, $H=H_p=(E,h_p)$ and $V=V_p=(E,g_p)$.
We use the isometric identification
\[
 H\oplus V\longrightarrow T_{(p,0)}TM,\qquad
 (X,Y)\longmapsto X^h+Y^o,\qquad Y^o=w(p)^{-1}Y^v .
\]
Let $\hh$ and $\kk$ be the restricted holonomy algebras of $G$
at $(p,0)$ and of $h$ at $p$, respectively. For $S\subset H\oplus V$
write $\sfix(S)=\{L\in\so(H\oplus V):L|_S=0\}$.
The adjoint $B^*$ of $B:H\to V$ uses $h_p$ on the domain and
$g_p$ on the range. Write
\[
 \MM(B)=\begin{pmatrix}0&-B^*\\B&0\end{pmatrix}.
\]

\begin{theorem}\label{residual}
Suppose $h(\grad_h w,\grad_h w)\ne0$ at some point of $M$.
At every $p\in M$ the holonomy algebra of \eqref{def} satisfies
\begin{equation}\label{formula}
 \boxed{\displaystyle
 \hh=\sfix(\N_p^h)+\{\diag(A,0):A\in\kk\}.}
\end{equation}
The sum need not be direct. The purely mixed elements satisfy
\begin{equation}\label{mixed}
 \{B:H\to V:\MM(B)\in\hh\}
 =\{B:H\to V:B|_{\N_p}=0\}.
\end{equation}
The fixed space of restricted holonomy is $(\N_p^{\kk})^h$, where $\N_p^{\kk}$ denotes the vectors of $\N_p$ annihilated by $\kk$.
These assertions hold in any signature, including when $\N_p$ is
degenerate, and on the component containing the zero section of
any open neighbourhood of that section.
\end{theorem}

\subsection{Block form and geometric consequences}\label{blockSec}
In the splitting $H\oplus V$ every element of $\so(H\oplus V)$ is a
matrix with diagonal blocks $A\in\so(H)$, $C\in\so(V)$ and mixed
block $B:H\to V$. Since an element of the right-hand side of
\eqref{formula} is determined on $\N_p^h$ by its component in $\kk$,
Theorem~\ref{residual} takes the form
\begin{equation}\label{blockform}
 \hh=\left\{\begin{pmatrix}A&-B^*\\B&C\end{pmatrix}:
 \begin{array}{l}
 A\in\so(H),\quad C\in\so(V),\quad B|_{\N_p}=0,\\[2pt]
 A|_{\N_p}=A'|_{\N_p}\ \text{for some }A'\in\kk
 \end{array}\right\}.
\end{equation}
The block $C$ is arbitrary, and the only restrictions on $A$ and $B$
concern the vectors of $\N_p$.

In the Riemannian case the hypothesis is simply that $w$ is
nonconstant. Writing $L=(\N_p^h)^\perp$, we obtain
\begin{equation}\label{group}
 \Hol^0_{(p,0)}(TM,G)
 =\big(\Hol^0_p(M,h)|_{\N_p}\big)\times\mathrm{SO}(L).
\end{equation}
Indeed the first factor acts on the horizontal copy of $\N_p$.
The orthogonal complement is invariant, and its entire rotation
algebra occurs independently by \eqref{formula}. The equality
follows by connectedness. In an orthonormal basis adapted to $\N_p^h\oplus L$ the algebra is block
diagonal,
\begin{equation}\label{blockdiag}
 \hh=\left\{\begin{pmatrix}A_0&0\\0&\Lambda\end{pmatrix}:
 A_0\in\kk|_{\N_p},\ \Lambda\in\so(L)\right\},
\end{equation}
and the group \eqref{group} consists of the matrices with diagonal
blocks $a_0\in\Hol^0_p(M,h)|_{\N_p}$ and $\lambda\in\mathrm{SO}(L)$.

For $f_1$ constant, the curvature of $\nabla$ kills $\N$ and its
restricted holonomy acts trivially there. For variable $f_1$, the
space of parallel fields can lose all information about $\N$.
In Example~\ref{hyp} the horizontal lift of a hyperbolic plane is
preserved, yet no nonzero vector in it is fixed. The holonomy algebra
has dimension seven, strictly between the dimensions six and fifteen
obtained from the radial operators and the fixed space alone.

We now present some geometric consequences. We say that $(TM,G)$ is
irreducible if $\hh$ preserves no proper nonzero subspace of
$H\oplus V$, and indecomposable if it preserves no proper nonzero
nondegenerate subspace. The same terms are used for $(M,h)$ and $\kk$.

\begin{corollary}\label{reduc}
Under the hypothesis of Theorem~\ref{residual} the following
assertions hold in any signature.
\begin{enumerate}
\item[(i)] $(TM,G)$ is irreducible if and only if $\N_p=0$, that is,
if and only if $\hh=\so(H\oplus V)$. This holds in particular if
$(M,h)$ is irreducible.
\item[(ii)] $(TM,G)$ is decomposable if and only if $\N_p$ contains a
nonzero nondegenerate subspace invariant under $\kk$.
\end{enumerate}
If $g$ is Riemannian and $r=\dim\N_p>0$, then $(TM,G)$ is locally the
product of an $r$-dimensional manifold with holonomy algebra
$\kk|_{\N_p}$ and an irreducible manifold of dimension $2n-r$ with
restricted holonomy group $\mathrm{SO}(2n-r)$.
\end{corollary}
\begin{proof}
At a point where $\grad_hw$ is non-null we have
$\N\subseteq\ker dw$, and hence $\dim\N_p\le n-1$ everywhere. If
$\N_p=0$, then \eqref{formula} gives $\hh=\so(H\oplus V)$, which acts
irreducibly since $2n\ge4$. If $\N_p\ne0$, then $\N_p^h$ is a proper
nonzero invariant subspace by \eqref{blockform}. Since $\N_p$ is
invariant under $\kk$ and proper, it vanishes when $(M,h)$ is
irreducible. This proves (i).

By \eqref{blockform} the algebra $\hh$ acts on $\N_p^h$ as $\kk$ acts on
$\N_p$, and one implication in (ii) follows. For the other one, let $F$
be a proper nonzero nondegenerate invariant subspace, so that
$F^\perp$ has the same properties, and put $L=(\N_p^h)^\perp$. We have
$\dim L\ge n+1\ge3$, and $x\wedge y\in\sfix(\N_p^h)\subseteq\hh$ for all
$x,y\in L$. Suppose that $F$ contains a vector $f\notin\N_p^h$. Since
$\N_p^h=L^\perp$, there exists $y\in L$ with $G(y,f)\ne0$. For every
$x\in L\cap f^\perp$ we obtain
\[
 (x\wedge y)f=G(y,f)x\in F ,
\]
and therefore $F$ contains the subspace $L\cap f^\perp$, whose
codimension in $L$ is at most one. If neither $F$ nor $F^\perp$ were
contained in $\N_p^h$, then both would contain a subspace of $L$ of
codimension at most one. As $\dim L\ge3$, these two subspaces would
have a nonzero intersection, which contradicts $F\cap F^\perp=0$. Hence
$F$ or $F^\perp$ is contained in $\N_p^h$, and it is the horizontal copy
of a nondegenerate subspace of $\N_p$ invariant under $\kk$. The
Riemannian assertion follows from \eqref{blockdiag} and the local de
Rham decomposition theorem.
\end{proof}

A degenerate $\N_p$ separates the two notions. In Example~\ref{nullline}
the space $\N_p$ is a null line, and the total space is reducible and
indecomposable.

The next three propositions use the curvature along the zero section.
They are proved in Section~\ref{conseq}.

\begin{proposition}\label{flatness}
In any signature $(TM,G)$ is flat if and only if $g$ and $h$ are flat,
$\nabla^2w=0$ and $h(\grad_hw,\grad_hw)=0$. If $g$ is Riemannian, this
means that $g$ and $h$ are flat and $w$ is constant.
\end{proposition}

For a Riemannian base a criterion of this kind is given in
\cite[Theorem~7]{BE}, and in \cite[Theorem~1]{DHA} for $f_1=1$. In
indefinite signature the weight of a flat metric need not be constant, as
Example~\ref{three} shows for affine $w$.

\begin{proposition}\label{symmetry}
Suppose that $h(\grad_hw,\grad_hw)\ne0$ at some point and that $\N_p=0$.
Then $(TM,G)$ is locally symmetric if and only if $g$ is flat and there
is a constant $\kappa\ne0$ such that
\begin{equation}\label{spaceform}
\begin{gathered}
 R^h(X,Y)Z=\kappa\{h(Y,Z)X-h(X,Z)Y\},\\
 \nabla^2w=-\kappa w\,h,\qquad h(\grad_hw,\grad_hw)=-\kappa w^2 ,
\end{gathered}
\end{equation}
where $R^h$ is the curvature of $\nabla$. In this case $G$ has constant
sectional curvature $\kappa$, and $\kappa<0$ if $g$ is Riemannian.
\end{proposition}

The half-space $x_n>0$ with its Euclidean metric $g$ and the weights
$f_1=x_n^{-2}$, $w=x_n^{-1}$ gives
$G=x_n^{-2}\sum_i(dx_i^2+du_i^2)$, which is the hyperbolic metric of
dimension $2n$. By contrast, the Sasaki metric of a Riemannian manifold
is locally symmetric only if it is flat \cite{Kow}.

\begin{proposition}\label{ricci}
Let $\Delta_hw$ be the trace of $\nabla^2w$ with respect to $h$. At
$(p,0)$, in any signature,
\begin{align*}
 \Ric^G(X^h,Y^h)&=\Ric^h(X,Y)-n\,w^{-1}\nabla^2w(X,Y),\qquad
 \Ric^G(X^h,Y^o)=0,\\
 \Ric^G(X^o,Y^o)&=-\big(w^{-1}\Delta_hw
   +(n-1)w^{-2}h(\grad_hw,\grad_hw)\big)g(X,Y).
\end{align*}
In particular, if $\Ric^G=\lambda G$, then on $M$
\[
 \Ric^h=n\,w^{-1}\nabla^2w+\lambda h,\qquad
 w^{-1}\Delta_hw+(n-1)w^{-2}h(\grad_hw,\grad_hw)=-\lambda .
\]
\end{proposition}

For a Riemannian base and $f_1=1$ the Ricci tensor was computed in
\cite[Section~4.2]{DHA}. The parallel forms and the absence of a
compatible K\"ahler structure are treated in Corollary~\ref{forms}.

\begin{remark}\label{sasakiRemark}
For the Sasaki metric, $f_1=f_2=1$ and Theorem~\ref{residual} does not
apply. In this case \cite[Theorem~5]{DI} shows that $\hh$ contains the
matrices
\[
 \begin{pmatrix}A&0\\0&C\end{pmatrix},\quad A,C\in\kk,
 \qquad\text{and}\qquad
 \MM\big((\tau^g_\gamma)^{-1}B_{X,Y}\tau^g_\gamma\big),\quad
 B_{X,Y}Z=\tfrac12R(X,Z)Y .
\]
The brackets of the mixed matrices contribute further diagonal blocks.
At the level of groups the first family gives the product
$\Hol^0_p(M,g)\times\Hol^0_p(M,g)$. The inclusion of
$\Hol_p(M,g)\times\Hol_p(M,g)$ stated in \cite[Theorem~5(1)]{DI} holds
when $\Hol_p(M,g)$ is connected, but not in general, since the two
diagonal blocks are transports along the same loop. For example, the
Sasaki metric of a flat Klein bottle is flat, and by
Corollary~\ref{full} its holonomy group consists of the matrices
$\diag(A,A)$ with $A\in\Hol_p(M,g)$. It has two elements, whereas the
product has four.
\end{remark}

\subsection{Directions not detected by the mixed blocks}
Let us return to the second question. Write $N$ for the common
kernel of the maps $B$ on the left of \eqref{mixed}. For any weights
we have $\N_p\subseteq N$. If $Z\in N$, the mixed curvatures along
the zero section imply that
\[
 dw_q(\tau^h_\gamma Z)=dw_p(Z)
 \qquad\text{for every path }\gamma:p\to q.
\]
We know the value on the right is zero under the hypothesis of
Theorem~\ref{residual}. What forces it to vanish when $\grad_h w$
is everywhere null?

Bring all the gradients back to $p$ by $h$-parallel transport and
denote their span by $U$. Let $\mathcal C_p$ consist of the vectors
whose $h$-parallel translates along every path belong to the
curvature nullity of $g$. The answer of Theorem~\ref{kernel} can
be stated as follows. The inclusion $\N_p\subseteq N$ is strict
precisely when $U$ is totally isotropic, $U\subseteq\mathcal C_p$,
and there is a $Z\in\mathcal C_p$ such that
\[
 dw_q(\tau^h_\gamma Z)=1
 \qquad\text{for every }\gamma:p\to q .
\]
Then $N=\N_p\oplus\R Z$. The bound of one dimension follows on
the zero section. To see why the gradients themselves must lie in
the curvature nullity, we transport $Z^h$ along a fibre and
differentiate the resulting field horizontally.

For flat $g$ we can go further. When $U$ is totally isotropic,
the mixed blocks are determined by the span $W$ of the
\emph{differences} of the transported gradients. The horizontal
blocks still involve $\Lambda^2U$. In Example~\ref{plane} a change
of weight leaves $U$ unchanged and reduces the dimension of the
algebra from nine to five. Theorem~\ref{flat} gives the full
calculation, which extends to warped products with flat fibre
(Corollary~\ref{warped}).

\medskip
\noindent\textit{Earlier work.}\enspace
The inclusions obtained by Dida and Ikemakhen
\cite[Theorem~5]{DI} for the Sasaki metric are described in
Remark~\ref{sasakiRemark}, and we use them for restricted holonomy.\footnote{The neutral metric in \cite{DI} is the
complete lift \cite{YI}. The two summands are totally isotropic
and the cross pairing is the base metric. Local symmetry passes
to this lift by \cite[Proposition~7.9, p.~208]{YK}, with the
converse following from \cite[Propositions~7.1, 7.2 and 7.5]{YK}.
On the round two-sphere the holonomy algebra contains a rotation
with nonzero square, so the additional composition condition in
\cite[Proposition~11]{DI} is unnecessary.}
Albuquerque studied weighted metrics on tangent bundles and their
sphere bundles \cite{AlW,AlC,AlH} and computed the Sasaki holonomy
for nonzero constant sectional curvature \cite{AlS}. For spherically symmetric vector
bundle metrics Albuquerque \cite[Sections~2.3--2.4, Proposition~2.1]{Al}
also obtains full holonomy from mixed curvature blocks under a
nonvanishing condition on the derivative of the horizontal
weight with respect to the squared fibre norm at zero. In \eqref{def}
both weights are pulled back from the base and remain constant
along each fibre.

Albuquerque's formula \cite[Theorem~1.1]{AlW} gives the connection
of the weighted metric $g^{f_1,f_2}$. Under the name \emph{twisted
Sasaki metric}, Belarbi and Elhendi
\cite[Theorems~3 and~6, proof of Theorem~7]{BE} computed the lift
formulas and curvature components in the Riemannian case.
Dida, Hathout and Azzouz \cite{DHA} studied the vertically rescaled
metric obtained for $f_1=1$.

An abelian algebra of mixed blocks already occurs in the warped
products over Brinkmann waves studied by Figueroa-O'Farrill
\cite[Section~4.2]{FO}. There $w$ depends on a null coordinate
whose differential is parallel, and the fibre may be curved.
For a flat fibre we allow the transported gradients to span a
space of arbitrary dimension. Even when each gradient is null,
two of its translates need not be orthogonal. In that case we
recover the formula of Theorem~\ref{residual}.

Section~\ref{nonNull} proves Theorem~\ref{residual}. The radial
generators of Section~\ref{null} have degree at most three in the
fibre variable. In Example~\ref{cone-cubics} the cubic terms
remove a fixed vector and increase the dimension from ten to
fifteen. Section~\ref{curved} determines the common kernel for
arbitrary $g$ and examines which maps on the quotient occur.

\section{Holonomy when the gradient is non-null somewhere}\label{nonNull}
\subsection{The two connections along the zero section}\label{zeroSec}
We use $R(X,Y)=[D_X,D_Y]-D_{[X,Y]}$ and
$(X\wedge Y)Z=g(Y,Z)X-g(X,Z)Y$ on $V$, with the analogous convention
on $H$ using $h$. Put
\[
 a=d\log w,\qquad a^\sharp=\grad_h\log w,\qquad
 c=h(a^\sharp,a^\sharp),\qquad S=w^{-1}\nabla^2 w .
\]
Here $S$ is a bilinear form. We write $R^h$ and $\RR$ for the
curvatures of $\nabla$ and $\D$, respectively. At $(p,u)$, the
connection of $G$ takes the form
\begin{align}
 \D_{X^h}Y^h&=(\nabla_XY)^h-\tfrac w2(R(X,Y)u)^o,\notag\\
 \D_{X^h}Y^o&=(D_XY)^o+\tfrac{w}{2f_1}(R(u,Y)X)^h,\label{conn}\\
 \D_{X^o}Y^h&=\tfrac{w}{2f_1}(R(u,X)Y)^h+a(Y)X^o,\notag\\
 \D_{X^o}Y^o&=-g(X,Y)(a^\sharp)^h.\notag
\end{align}
These are the formulas of \cite[Theorem~3]{BE} with the vertical
lifts normalized. To check the factors in arbitrary signature, use
\[
 [X^h,Y^h]=[X,Y]^h-w(R(X,Y)u)^o,\qquad
 [X^h,Y^o]=(D_XY)^o-a(X)Y^o .
\]
In the Koszul formula the horizontal pairing in the first line
gives the connection of $h$. The pairing with $Z^o$ gives
$-wg(R(X,Y)u,Z)/2$. By metric compatibility and pair symmetry,
the horizontal part of the second line has coefficient $w/(2f_1)$.
The derivative of $w^{-1}$ cancels the vertical scalar term in
that line. Torsion freeness gives the third line, and pairing with
$Z^h$ in the last gives $-a(Z)g(X,Y)$.

For $\Gamma=(\gamma,0)$ the resulting transport is
\begin{equation}\label{transport}
 P_\Gamma=\diag(\tau^h_\gamma,\tau^g_\gamma).
\end{equation}
Each entry is an isometry for its own metric. In particular, for
$B:H_q\to V_q$ and a path from $p$ to $q$,
\begin{equation}\label{conj}
 P_\Gamma^{-1}\MM(B)P_\Gamma
 =\MM\big((\tau^g_\gamma)^{-1} B\,\tau^h_\gamma\big).
\end{equation}
If both summands are instead expressed using $g$ on both
copies of the tangent space, the horizontal transport becomes
$\sqrt{f_1(q)/f_1(p)}\,\tau^h_\gamma$. Our choice of $H$ and $V$
keeps this change of scale out of \eqref{conj}.

\begin{proposition}\label{zero}
At $(p,0)$, with $K_{X,Y}=f_1(p)^{-1}R(X,Y)$, one has
\begin{align}
 \RR(X^h,Y^h)&=\diag(R^h(X,Y),R(X,Y)),\label{hor}\\
 \RR(X^o,Y^o)&=\diag(K_{X,Y},-cX\wedge Y),\label{ver}\\
 \RR(X^h,Y^o)&=\MM(B_{X,Y}),\qquad
 B_{X,Y}Z=S(X,Z)Y+\tfrac12 R(X,Z)Y .\label{mix}
\end{align}
\end{proposition}
\begin{proof}
Formula \eqref{transport} gives \eqref{hor}. The reflection
$(p,u)\mapsto(p,-u)$ is an isometry. Its differential at zero
is $\diag(I,-I)$, so the first two curvature operators preserve
the splitting and the last interchanges the summands.
Pair symmetry gives the horizontal block of \eqref{ver}, since
$h(K_{X,Y}Z,W)=g(R(Z,W)X,Y)$. The last two lines of \eqref{conn}
give the vertical block.

To compute \eqref{mix}, take $D$-normal extensions at $p$ and put
$C_XZ=\nabla_XZ-D_XZ$. In the vertical coordinate of
$\RR(X^h,Y^o)Z^h$ the three terms in the definition of curvature
give, respectively,
\[
 (D_Xa)(Z)Y,\qquad -a(C_XZ)Y+\tfrac12 R(X,Z)Y,\qquad
 a(X)a(Z)Y .
\]
The curvature term comes from differentiating $u$ in direction
$Y^o$. The scalar terms add up to
$(\nabla_X a)(Z)+a(X)a(Z)=S(X,Z)$. Skew-adjointness determines
the other block.
\end{proof}

For $f_1=1$, subtracting \eqref{ver} from \eqref{hor} gives the
purely vertical operator $\diag(0,R(X,Y)+cX\wedge Y)$.
If $w$ is also constant, transporting these operators along the
zero section and applying Ambrose--Singer \cite{AS} gives two
independent copies of the base algebra, as in \cite{DI}.
For variable $w$ this subtraction can give zero even on a
nonflat base. We next obtain the vertical algebra directly.

\subsection{Curvature transported along a fibre radius}\label{rad}
Fix $p$ and use the preceding splitting along the whole fibre.
For $X\in V$ put $M_X=\MM(X\otimes a)$, where
$(X\otimes a)Z=a(Z)X$ for $Z\in H$.

\begin{proposition}\label{line}
Let $X,Y\in E$, $\sigma(t)=(p,tX/w(p))$ and $K=K_{X,Y}$.
In the above identifications parallel transport along $\sigma$ is
$P_t=\exp(-t M_X)$, and
\begin{equation}\label{affine}
 \RR_{\sigma(t)}(X^o,Y^o)=
 \operatorname{diag}(K,-cX\wedge Y)
 +\tfrac t2\mathcal M\big(X\otimes(a\circ K)\big).
\end{equation}
\end{proposition}
\begin{proof}
In the fibre coordinate $v=w(p)u$ the constant vector $U$ represents
$U^o$. By \eqref{conn} the connection matrix in this direction is
\[
 \Omega_U(v)=M_U+\tfrac12\operatorname{diag}(K_{v,U},0).
\]
In particular $\Omega_X(tX)=M_X$. The curvature is
$\partial_X\Omega_Y-\partial_Y\Omega_X+[\Omega_X,\Omega_Y]$.
The difference of the derivatives is $\operatorname{diag}(K,0)$.
The identities
\[
 [M_X,M_Y]=\operatorname{diag}(0,-cX\wedge Y),\qquad
 [M_X,\operatorname{diag}(K,0)]=\mathcal M(X\otimes(a\circ K))
\]
give \eqref{affine}.
\end{proof}

\begin{remark}
The term linear in $t$ also follows from the vertical component
in \cite[Theorem~6(3)]{BE}. For $f_1=1$ and $f=w^2$, the vertical
component of $\RR(X^v,Y^v)Z^h$ at $u=tX/w(p)$ equals
$\frac{t}{4w(p)}df_p(R(X,Y)Z)X^v$. The formula printed in
\cite[Proposition~3(2)]{DHA} gives only the horizontal component.
We need both components in taking the derivatives below.
\end{remark}
\begin{lemma}\label{vert}
If $c\ne0$, then $\hh$ contains $\mathcal M(Y\otimes a)$ for every
$Y\in V$ and $0\oplus\so(V)$. Arbitrarily short radial segments
at $p$ suffice.
\end{lemma}
\begin{proof}
Take $g(X,X)=\varepsilon=\pm1$, $Y\perp X$, and put $d=\varepsilon c$.
With the notation of Proposition~\ref{line}, set
\[
 D_0=\operatorname{diag}(K,-cX\wedge Y),\quad
 U=\mathcal M(X\otimes(a\circ K)),\quad V_0=\mathcal M(Y\otimes a).
\]
Set $L=\operatorname{ad}M_X$. By Ambrose--Singer, for small $t$ we have
\[
 A(t)=P_t^{-1}\RR_{\sigma(t)}(X^o,Y^o)P_t
     =e^{tL}(D_0+tU/2)\in\hh .
\]
In particular $LD_0=U-dV_0$, so that $A'(0)=3U/2-dV_0$.
To separate the two terms we use one more odd derivative. On the plane
$\Pi=\operatorname{span}\{(a^\sharp,0),(0,X)\}$ we have
$M_X^2=-dI$, and $M_X$ vanishes on $\Pi^\perp$.
Both $U$ and $V_0$ interchange $\Pi$ and $\Pi^\perp$, since
$a(Ka^\sharp)=0$ and $g(X,Y)=0$. Thus $L^2U=-dU$ and $L^2V_0=-dV_0$,
as follows by expanding the double commutator. Consequently
\[
 A^{(3)}(0)=L^2(LD_0+3U/2)=-d(5U/2-dV_0),\qquad
 \boxed{5dA'(0)+3A^{(3)}(0)=-2d^2 V_0.}
\]
These derivatives belong to the holonomy algebra, a finite-dimensional
linear subspace. Taking $Y$ successively in a pseudo-orthonormal
basis and $X$ a different basis vector gives every $V_0$ by linearity.
Finally $[M_X,M_Y]=\operatorname{diag}(0,-cX\wedge Y)$.
\end{proof}

\begin{corollary}\label{min}
At a point where $c\ne0$, the span of the operators in
Lemma~\ref{vert} is $\sfix((\ker a)^h)$, of dimension $\binom{n+1}{2}$.
\end{corollary}
\begin{proof}
They annihilate $(\ker a)^h$ and their span has dimension
$\binom n2+n$. The orthogonal complement of $(\ker a)^h$ is the
nondegenerate space $\R(a^\sharp)^h\oplus V$ of dimension $n+1$.
Its skew endomorphisms have the same dimension as this span.
\end{proof}

\subsection{Proof of Theorem~\ref{residual}}\label{proofSec}
It suffices to work at a point
$p$ where $c\ne0$. In fact \eqref{transport} identifies the two
splittings at the ends of a path and transports $\N$ to itself.
The argument works on $TM$ and on the component of any open
neighbourhood containing the whole zero section. Only the radii at
$p$ have to be taken short enough to remain in that component.

Put
\[
 \mathcal B=\{B\in\operatorname{Hom}(H,V):\MM(B)\in\hh\},
 \qquad N=\bigcap_{B\in\mathcal B}\ker B .
\]
We first prove $N=\N_p$. Let $Z\in N$ and let $\gamma$ be any path
from $p$ to $q$. By \eqref{mix}, \eqref{conj} and Ambrose--Singer,
$(\tau^g_\gamma)^{-1}B_{X,Y}\tau^h_\gamma$ belongs to $\mathcal B$
for all $X,Y\in T_qM$. Put $Z_q=\tau^h_\gamma Z$. Varying $Y$ gives
the identity on $T_qM$
\[
 S(X,Z_q)I+\tfrac12 R(X,Z_q)=0 .
\]
The first term is self-adjoint for $g_q$ and the second is
skew-adjoint. Both vanish. Apply this argument to all initial
segments of $\gamma$. For the parallel translate $Z(t)$ we have
\[
 \frac{d}{dt}dw_{\gamma(t)}(Z(t))
 =(\nabla^2w)(\dot\gamma(t),Z(t))=0 .
\]
At $p$, Lemma~\ref{vert} implies $a(Z)=0$. Consequently
$Z_q\in\K_q$ for every path, which is exactly the condition in
\eqref{core}. No path independence of $Z_q$ has been assumed.

Conversely, every local section $Z$ of $\N$ satisfies $R(X,Z)=0$,
$R(X,Y)Z=0$ and $dw(Z)=0$. Substitution in \eqref{conn} yields
\begin{equation}\label{pull}
 \D_{X^h}Z^h=(\nabla_X Z)^h,\qquad \D_{X^o}Z^h=0 .
\end{equation}
Thus $\N^h$ is parallel and the induced connection is the pullback
of $\nabla|_{\N}$. Any $\MM(B)\in\hh$ sends $\N_p^h$ into $\N_p^h$
and also into $V$. Hence $B$ kills $\N_p$, proving the reverse
inclusion.

Write $N^0\subset H^*$ for the annihilator of $N$.
We next show that $\mathcal B=V\otimes N^0$. Fix $B\in\mathcal B$ and
subtract $(Ba^\sharp)\otimes a/c$ from $B$. The remainder $B_0$
still belongs to $\mathcal B$ and $B_0a^\sharp=0$.
For $Y\in V$ put $\lambda=Y^\flat\circ B_0$. Direct multiplication gives
\[
 [\mathcal M(Y\otimes a),\mathcal M(B_0)]
     =\operatorname{diag}(A,0),\qquad A=\lambda^\sharp\wedge a^\sharp .
\]
Bracketing $\operatorname{diag}(A,0)$ with $\mathcal M(U\otimes a)$
gives $\mathcal M(cU\otimes\lambda)$, since $a\circ A=-c\lambda$.
Restoring the subtracted term shows that $U\otimes(Y^\flat\circ B)$
belongs to $\mathcal B$ for every $U,Y$. The span of these covectors
as $B,Y$ vary has annihilator $N$, proving the assertion.
This works also in dimension two and requires no nondegeneracy of $N$.

For $U,W\in N^\perp$ and $Y\in V$ with $g(Y,Y)=\pm1$ we have
\[
 [\mathcal M(Y\otimes U^\flat),\mathcal M(Y\otimes W^\flat)]
       =\operatorname{diag}(-g(Y,Y)U\wedge W,0).
\]
These horizontal blocks exhaust the skew maps killing $N$.
Indeed lowering an index identifies them with alternating forms on
$H/N$, that is, with $\Lambda^2 N^0$.
The mixed blocks and the vertical rotations from Lemma~\ref{vert}
therefore give
\begin{equation}\label{lower}
 \sfix(\N_p^h)\subseteq\hh .
\end{equation}
This proves \eqref{mixed} as well. In this calculation $\flat$ and
$\sharp$ are taken in the summand to which the vector or covector
belongs.

It remains to determine the action on $\N_p^h$. By \eqref{hor} and \eqref{transport}, the diagonal elements of
$\hh$ obtained by transporting horizontal curvatures along the zero
section project onto $\kk$ after taking their linear span.
Indeed their first blocks are exactly the transported curvatures
in the Ambrose--Singer theorem for $h$. Subtracting the available
vertical rotations shows that $\diag(A,0)\in\hh$ for every $A\in\kk$.

For the reverse inclusion, \eqref{pull} identifies the restricted
action on $\N_p^h$ with the restriction of $\Hol^0_p(M,h)$ to $\N_p$.
Every contractible loop projects to a contractible loop, and every
contractible loop on the base lifts to a contractible loop on the
zero section. Thus for every $L\in\hh$ there is $A\in\kk$ with
$(L-\diag(A,0))|_{\N_p^h}=0$. This proves \eqref{formula}.
Finally, the vertical component of any fixed vector must vanish,
since the vertical rotations have no common nonzero fixed vector
for $n\ge2$. The mixed blocks then force its horizontal component
to lie in $\N_p$, where it must be fixed by $\kk$. This completes
the proof of Theorem~\ref{residual}. \hfill$\square$

At a point where $c\ne0$ we can now characterize equality in
both bounds. With $F=\N_p^{\kk}$ one has
\[
 \sfix((\ker a)^h)\subseteq\hh\subseteq\sfix(F^h).
\]
The upper inclusion is an equality precisely when $F=\N_p$.
The lower one is an equality precisely when $F=\N_p=\ker a$.
Indeed the purely mixed blocks determine $\N_p$ by their common
kernel, and each of the two bounding algebras fixes its defining
space pointwise. The converses follow from \eqref{formula}.

\begin{corollary}\label{fields}
Under the hypotheses of Theorem~\ref{residual}, all parallel fields
on the universal cover of $(TM,G)$ are horizontal lifts of
$\nabla$-parallel fields on $\widehat M$ taking values in the lift
of $\K$. For $r=\dim\N_p$ one has
\[
 \dim\hh=\binom{2n-r}{2}+\dim(\kk|_{\N_p}).
\]
\end{corollary}
\begin{proof}
The differential of the covering $\widehat M\to M$ is the universal
covering $T\widehat M\to TM$. A vector of $\N_p^{\kk}$ extends by parallel
transport on $\widehat M$ to a section of the lifted $\N$.
Its horizontal lift is parallel by \eqref{pull} and uniqueness
gives every parallel field this way. The restriction map on
$\N_p^h$ has kernel $\sfix(\N_p^h)$ by \eqref{lower}.
Lowering an index identifies this kernel with the alternating
forms on $(H\oplus V)/\N_p^h$, giving the formula even for a
degenerate $\N_p$.
\end{proof}

\begin{remark}
There is also a local version of the assertion about fields.
Let $U$ be a connected open set containing a point where $c\ne0$,
and let $\Omega\subset TU$ be an open neighbourhood of the zero
section over $U$, star-shaped about zero in each fibre. Apply
Theorem~\ref{residual} to $U$, using paths in $U$ in \eqref{core}.
A parallel field on $\Omega$ is horizontal along the zero section
by the fixed-space assertion. Its restriction gives a
$\nabla$-parallel field $Z$ on $U$ with values in $\K$.
Now \eqref{pull} and uniqueness along the fibre segments show that
the original field equals $Z^h$ throughout $\Omega$.
Conversely every such $Z$ has a parallel lift.
\end{remark}

\subsection{A preserved plane with no fixed vectors}
In both examples below the action on $\N_p^h$ is the full group
of rotations of a plane, although $g$ is flat only in the first.
\begin{example}\label{hyp}
On $\R_x\times(0,\infty)_r\times(-1,1)_s$ let
\[
 g=dx^2+dr^2+r^2ds^2,\qquad f_1=r^{-2},\qquad w=e^s .
\]
The metric $g$ is Euclidean in cylindrical coordinates, whereas
\[
 h=r^{-2}(dx^2+dr^2)+ds^2
\]
is the product of a hyperbolic plane and an interval. Here $c=1$
and $\K=\ker ds=T\mathbb H^2$ is already parallel for $\nabla$.
Thus $\N=\K$. Its restricted holonomy is $\mathrm{SO}(2)$ and
$\N_p^{\kk}=0$. Formula \eqref{group} gives
$\mathrm{SO}(2)\times\mathrm{SO}(4)$.

There is a direct check. A $g$-parallel frame gives fibre coordinates
$u_1,u_2,u_3$ in which
\[
 G=\frac{dx^2+dr^2}{r^2}+ds^2+e^{2s}\sum_{j=1}^3du_j^2 .
\]
With $z=e^{-s}$ the last four directions form a hyperbolic metric.
The two factors therefore have independent rotation algebras.
In particular
\[
 \sfix((\ker a)^h)\ \subsetneq\ \hh\
 \subsetneq\ \sfix((\N_p^{\kk})^h),
 \qquad 6<7<15
\]
where the integers are the respective dimensions. A classification
based only on parallel vector fields would miss the first factor.
\end{example}

\begin{example}\label{cone}
The same residual action occurs when $g$ is curved. Add a coordinate
$t\in\R$ to the preceding domain and take
\[
 g=dx^2+dr^2+r^2(ds^2+dt^2),\qquad f_1=r^{-2},\qquad w=e^s .
\]
In the orthonormal frame
$\partial_x,\partial_r,r^{-1}\partial_s,r^{-1}\partial_t$
the only nonzero sectional curvature among the coordinate planes
is $-r^{-2}$ on the last plane. Indeed
$D_{\partial_i}\partial_j=-r\delta_{ij}\partial_r$ and
$D_{\partial_i}\partial_r=D_{\partial_r}\partial_i=r^{-1}\partial_i$
for $i,j\in\{s,t\}$, with all other coordinate derivatives zero.
These identities give curvature nullity
$\operatorname{span}\{\partial_x,\partial_r\}$.
This is $\K$, and $h$ is the product of the same hyperbolic plane
and a flat two-dimensional domain. Hence $\N=\K$ and
$\Hol^0(TM,G)=\mathrm{SO}(2)\times\mathrm{SO}(6)$ by \eqref{group}.
Here the nullity condition removes $\partial_t$ from $\ker dw$.
\end{example}

\subsection{Components and parallel forms}
For a loop $\gamma$ based at $p$ the two entries of
\eqref{transport} have the same orientation sign. Indeed they
are transports in the same underlying real vector bundle.
Write $\mathcal H_p$ for the group of these pairs of transports
along the same loops.

\begin{corollary}\label{full}
For arbitrary positive weights, in either signature,
\[
 \Hol_{(p,0)}(TM,G)=\Hol^0_{(p,0)}(TM,G)\,\mathcal H_p .
\]
In the Riemannian case with nonconstant $w$, the component group is
isomorphic to
\[
 \big(\Hol_p(M,h)|_{\N_p}\big)\big/\big(\Hol^0_p(M,h)|_{\N_p}\big).
\]
\end{corollary}
\begin{proof}
Fibre contraction deforms every based loop to the zero lift of
its projection. The two transports therefore differ by an element
of restricted holonomy. In the Riemannian case the full group acts on
$\N_p^h$ through the full base action by \eqref{pull}. If this
restriction belongs to the connected image, multiply by a restricted
element to make the action trivial on $\N_p^h$. The remaining action
on $L$ has determinant one by the orientation observation and hence
belongs to the restricted group by \eqref{group}.
\end{proof}

\begin{corollary}\label{forms}
In the Riemannian case with $w$ nonconstant put
$m=2n-\dim\N_p$ and
$d_i=\dim(\Lambda^i\N_p^*)^{\Hol^0_p(M,h)}$, with $d_i=0$
outside the usual range. On the universal cover of $(TM,G)$ the
space of parallel $j$-forms has dimension $d_j+d_{j-m}$. No
neighbourhood of the zero section admits a parallel almost complex
structure compatible with $G$.
\end{corollary}
\begin{proof}
The only invariant forms for $\mathrm{SO}(L)$ are scalars and
multiples of the volume form. In each intermediate degree a half-turn
reversing a basis vector in a given multi-index and one outside it
forces that coefficient to vanish. Apply \eqref{group} to the
exterior algebra of the orthogonal sum. As $m\ge n+1\ge3$, every
parallel two-form annihilates $L$. This rules out a fundamental
form, also locally around the whole zero section by
Theorem~\ref{residual}.
\end{proof}

\subsection{Flatness, local symmetry and Ricci curvature}\label{conseq}
We now prove the three propositions stated in Section~\ref{blockSec}.
If $g$ is flat, then in local coordinates in which $D$ is trivial the
metric \eqref{def} takes the form
\begin{equation}\label{flatfibre}
 G=\sum_{i,j}h_{ij}(x)\,dx_i\,dx_j+w(x)^2\sum_j\varepsilon_j\,du_j^2,
 \qquad \varepsilon_j=\pm1 .
\end{equation}
Its coefficients do not depend on $u$, and hence the translations in the
fibres are local isometries. It follows that an identity between $\RR$
and $G$ holds on $TM$ as soon as it holds along the zero section.

\begin{proof}[Proof of Proposition~\ref{flatness}]
Suppose that $\RR=0$. By \eqref{hor} we have $R^h=0$ and $R=0$. Since
$n\ge2$, it follows from \eqref{ver} that $c=0$, and \eqref{mix} gives
$S=0$. Conversely, under the stated conditions $R$, $R^h$, $K$, $c$ and
$S$ vanish, so that $\RR=0$ along the zero section by
Proposition~\ref{zero}. As $g$ is flat, we conclude from \eqref{flatfibre}
that $\RR=0$ on $TM$. In the Riemannian case the condition
$h(\grad_hw,\grad_hw)=0$ means that $w$ is constant.
\end{proof}

\begin{proof}[Proof of Proposition~\ref{symmetry}]
Suppose that $\D\RR=0$. Then $\RR$ at $(p,0)$ is invariant under $\hh$,
which equals $\so(H\oplus V)$ by Corollary~\ref{reduc}. We claim that an
algebraic curvature tensor on a space of dimension $m\ge4$ which is
invariant under the whole orthogonal algebra is a multiple of the
curvature tensor of constant curvature. After complexification, such a
tensor is a symmetric endomorphism of $\Lambda^2$ commuting with
$\so(m)$. For $m\ge5$ this representation is irreducible, and the
endomorphism is a scalar. For $m=4$ it is a linear combination of the
identity and the Hodge operator, and the first Bianchi identity
eliminates the latter. This proves the claim. Since $\RR$ is parallel, we
obtain a constant $\kappa$ with $\RR(\xi,\eta)=\kappa\,\xi\wedge\eta$ on
$TM$. We compare this with Proposition~\ref{zero}. The vertical block
of \eqref{hor} gives $R=0$, and its horizontal block gives the first
identity in \eqref{spaceform}. The vertical block of \eqref{ver} yields
$c=-\kappa$, which is the last identity, and $\kappa\ne0$ because $c$ is
nonzero somewhere. Finally
\[
 \kappa(X^h\wedge Y^o)Z^h=-\kappa h(X,Z)Y^o ,
\]
and \eqref{mix} gives $S=-\kappa h$, which is the second identity.

Conversely, if $g$ is flat and \eqref{spaceform} holds, then the same
comparison shows that $\RR(\xi,\eta)=\kappa\,\xi\wedge\eta$ along the
zero section. By \eqref{flatfibre} this identity holds on $TM$, so that $G$
has constant curvature $\kappa$ and is locally symmetric. If $g$ is
Riemannian, then $\kappa=-c<0$.
\end{proof}

\begin{proof}[Proof of Proposition~\ref{ricci}]
Let $(e_i)$ and $(v_j)$ be pseudo-orthonormal bases for $h_p$ and $g_p$,
with signs $\varepsilon_i$ and $\delta_j$. By \eqref{hor} the vectors
$e_i^h$ contribute $\Ric^h(X,Y)$ to $\Ric^G(X^h,Y^h)$. By \eqref{mix} the
contribution of the vectors $v_j^o$ is
\[
 -\sum_j\delta_j\,g(B_{X,v_j}Y,v_j)
 =-n\,S(X,Y)-\tfrac12\sum_j\delta_j\,g(R(X,Y)v_j,v_j)=-n\,S(X,Y).
\]
In the same way the vectors $e_i^h$ contribute
\[
 -\sum_i\varepsilon_i\,g(B_{e_i,X}e_i,Y)
 =-\sum_i\varepsilon_i\,S(e_i,e_i)\,g(X,Y)
\]
to $\Ric^G(X^o,Y^o)$, and by \eqref{ver} the vectors $v_j^o$ contribute
$-(n-1)c\,g(X,Y)$. The operators \eqref{hor} and \eqref{ver} preserve the
splitting and \eqref{mix} interchanges its summands, whence
$\Ric^G(X^h,Y^o)=0$. The last assertion follows from \eqref{def}.
\end{proof}

\subsection{Vertical rescaling}\label{cases}
Suppose $f_1$ is constant. Let $\pi_0:\widehat M\to M$ be the
universal covering and identify the tangent space at a chosen lift
of $p$ with $E$. Put
\[
 F_p=\{Z_{\hat p}:\widehat D Z=0,\ Z(w\circ\pi_0)=0
             \text{ on }\widehat M\}.
\]
Deck transformations preserve the space of such fields, so the
choice of lift is immaterial.

\begin{corollary}\label{main}
If $f_1$ is constant and $\grad_g w$ is non-null somewhere, then
$\N_p=F_p$ and $\hh=\sfix(F_p^h)$ in any signature.
In the Riemannian case let $W=F_p^\perp$ and $k=\dim F_p$. Then
\begin{equation}\label{blocks}
 \hh=\left\{\begin{pmatrix}A&-B^*\\B&C\end{pmatrix}:
 A\in\so(W),\ B\in\operatorname{Hom}(W,V),\ C\in\so(V)\right\},
\end{equation}
where $A$ and $B$ vanish on $F_p$. The restricted group acts as
$\mathrm{SO}(2n-k)$ on $(F_p^h)^\perp$ and fixes $F_p^h$ pointwise.
The mixed space has dimension $n(n-k)$.
\end{corollary}
\begin{proof}
Since $\nabla=D$, the induced connection on $\N$ has zero
curvature by the definition of $\K$. Its parallel sections are obtained from
arbitrary initial values by parallel transport on $\widehat M$,
and they annihilate the lifted $w$. Conversely a parallel field
annihilating the weight has values in the curvature nullity along
every path, hence in $\N$. Now $\kk$ annihilates $\N_p$ and the
assertions follow from Theorem~\ref{residual}.
\end{proof}

For $f_1=1$ we write $G^f$ for $G$ with $f=w^2$. In this case
Corollary~\ref{forms} gives $\binom{k}{j}+\binom{k}{j-m}$, and
the component group is the image of $\Hol_p(M,g)$ on $F_p$.
We keep $f_1=1$ and $w$ nonconstant for the rest of this section.

If the Riemannian base has irreducible nontrivial restricted holonomy, it
admits no nonzero parallel field on its universal covering. Thus, for
example, a Riemannian base with restricted holonomy $\mathrm G_2$
or $\mathrm{Spin}(7)$ gives $\mathrm{SO}(14)$ or $\mathrm{SO}(16)$,
respectively, for every nonconstant weight. More generally the same
conclusion of full restricted holonomy holds on products of such
factors, even if the weight varies on only one factor.
For a complete Riemannian base write
$\widehat M=\R^r\times M_0$ by de Rham decomposition, with $M_0$
having no Euclidean factor. If $s$ is the dimension of the span in
$\R^r$ of all Euclidean gradients of the lifted $w$, then
\[
 \Hol^0(TM,G^f)\simeq\mathrm{SO}(2n-r+s)
 \qquad(w\text{ nonconstant}).
\]
Indeed a parallel field is a constant Euclidean vector, and the
condition on $w$ is precisely orthogonality to this span.

\begin{example}
On $\R^n$ with its Euclidean metric let
$w=1+\sum_{i=1}^s x_i^2$, $1\le s\le n$, and $f=w^2$.
The parallel fields annihilating $w$ are spanned by
$\partial_{s+1},\ldots,\partial_n$. In the natural coordinates,
\[
 G^f=\sum_{i=s+1}^n dx_i^2+
 \left(\sum_{i=1}^s dx_i^2+
 \left(1+\sum_{i=1}^s x_i^2\right)^2\sum_{j=1}^n du_j^2\right).
\]
The restricted holonomy is $\mathrm{SO}(n+s)$ on the second factor.
For $s=n$ the base is flat and the tangent bundle has full
restricted holonomy.
\end{example}

\begin{example}
Let $M$ be the upper half-space $x_n>0$ with metric
$g=x_n^{-2}\sum_i dx_i^2$ and put $w=x_n$. Here $c=1$ and
$R(X,Y)=-X\wedge Y$. Hence the vertical operator obtained
by subtracting \eqref{ver} from \eqref{hor} vanishes identically. The base has no
parallel field other than zero. The holonomy is nevertheless
$\mathrm{SO}(2n)$ by Corollary~\ref{main}. This example explains
the use of radial transport in Lemma~\ref{vert}.
\end{example}

\begin{example}
The curvature along the zero section alone need not suffice.
On the Euclidean half-space $x_1>0$ take $w=x_1$.
Since $R=S=0$, all the operators in \eqref{mix} vanish.
Yet for each $Y\in E$, choosing a unit $X\perp Y$ in
Lemma~\ref{vert} gives
\[
 A'(0)=-x_1^{-3}\mathcal M(Y\otimes dx_1).
\]
Here $F_p=\ker dx_1$. As $Y$ varies, these derivatives give
precisely the $n$ independent mixed directions in \eqref{blocks}.
The remaining metric $dx_1^2+x_1^2\sum_jdu_j^2$ is a cone.
Corollary~\ref{main} gives $\mathrm{SO}(n+1)$ on this factor,
whereas curvature transported along the zero section generates
only $\mathrm{SO}(n)$ at the group level.
\end{example}

\begin{example}
Consider the quotient of the Euclidean plane by the group generated
by $(x,y)\mapsto(x+1,-y)$ and put $w=2+\cos(2\pi x)$. The line
$F_p$ is represented on the covering by $\R\partial_y$.
The restricted group is $\mathrm{SO}(3)$. The generator acts
on this line by $-1$, so the full group has two components.
In particular, using only globally defined parallel fields of the
quotient in Corollary~\ref{main} would give an incorrect answer.
\end{example}

\begin{example}\label{nullline}
A degenerate fixed space can occur under the hypotheses of
Corollary~\ref{main}. On $\R^3$ with $g=2\,du\,dv+dx^2$ take
$w=\exp(x+u^2)$. Then $c=1$. A constant field annihilates $w$
precisely when it is a multiple of $\partial_v$. Thus $F_p$ is a
null line. The horizontal algebra $\Lambda^2(F_p^\perp)$ is generated
by $\partial_v\wedge\partial_x$. It has dimension one, whereas the
mixed and vertical spaces have dimensions six and three.
\end{example}

\section{Null gradients and radial generators}\label{null}
\subsection{A radially parallel frame}
We return to the two weights in \eqref{def}. Assume that
$b=\grad_h w$ satisfies $h(b,b)=0$ everywhere. We allow $b$
to vanish, so this includes the case of constant vertical weight.
Write $\mathfrak d$ for the holonomy algebra of $\nabla\oplus D$.
The two entries arise from the same base paths. In particular,
$\mathfrak d$ need not be the product of the separate algebras.

At $q\in M$ use the original fibre variable $u$ and the splitting
$X^h+Y^o$. For $X,Y\in T_qM$ put
\[
\begin{aligned}
 N_u&=\MM(u\otimes dw),& J&=\operatorname{ad}N_u,\\
 H_X&=\MM(u\otimes\nabla^2w(X,\cdot)),&
 T_X&=-\tfrac w2\MM(Z\mapsto R(X,Z)u),\\
 L_Y&=\tfrac{w^2}{2f_1}\diag(R(u,Y),0).
\end{aligned}
\]
A bar denotes conjugation back to $p$ by \eqref{transport} along
a path $\gamma$ from $p$ to $q$.

\begin{theorem}\label{jets}
The restricted algebra $\hh$ is generated by $\mathfrak d$ and the
transports back to $p$ of the following six operators, as
$q,\gamma,X,Y,u$ vary.
\begin{equation}\label{six}
 \begin{array}{lll}
 T_X-H_X,&J(T_X-H_X/2),& J^2T_X/2,\\
 L_Y,& JL_Y,& J^2L_Y/2 .
 \end{array}
\end{equation}
The same algebra is obtained on any connected open neighbourhood
of the zero section.
\end{theorem}
\begin{proof}
Let $\nabla^0$ be the pullback of $\nabla\oplus D$.
Along a curve $(q(s),u(s))$ put $X=\dot q$, $Y=D_su$.
By \eqref{conn},
\[
 \D_s-\nabla^0_s=T_X+N_Y+L_Y,\qquad
 \nabla^0_sN_u=H_X+N_Y .
\]
Transport along the radius from $(q,0)$ to $(q,u)$ is $P=e^{-N_u}$.
In the transported frame, differentiation of the exponential gives
\begin{equation}\label{gauge}
 C(X,Y)=e^J(T_X+N_Y+L_Y)-\int_0^1e^{sJ}(H_X+N_Y)\,ds
\end{equation}
for the difference from $\nabla^0$. Indeed $P^{-1}(\nabla^0_s P)$ is the negative of the integral.

There is a small point about the degree in $u$. Writing $N=N_u$,
we have $N^2=\diag(-g(u,u)b\otimes dw,0)$ and $N^3=0$. The latter
identity still leaves two terms in the third commutator,
\[
 J^3 S'=3(NS'N^2-N^2S'N).
\]
Now $N^2$ takes its values in $\R(b,0)$. For $S'=T_X$ the vector
$S'(b,0)$ is vertical and orthogonal to $u$, since
$g(R(X,b)u,u)=0$. For $S'=L_Y$ it is horizontal and orthogonal
to $b$, since $h(R(u,Y)b,b)=0$. In either case $S'(b,0)\in\ker N$,
so $NS'N^2=0$ and, by taking adjoints, $N^2S'N=0$.

Also $JN_Y=0$. Differentiating $h(b,b)=0$ gives
$h(b,\nabla_Xb)=0$, whence
\[
 JH_X=-g(u,u)\diag(b\wedge\nabla_X b,0),\qquad J^2H_X=0 .
\]
The terms in $N_Y$ cancel in \eqref{gauge}, leaving
\[
 \begin{aligned}
 C(X,0)&=T_X-H_X+J(T_X-H_X/2)+J^2T_X/2,\\
 C(0,Y)&=L_Y+JL_Y+J^2L_Y/2 .
 \end{aligned}
\]

It remains to see that each coefficient occurs in the algebra.
The zero section already supplies $\mathfrak d$ by \eqref{transport}.
Choose $q(0)=q$, $\dot q(0)=X$ and, in a $D$-parallel frame along
$q(s)$, put $u_r(s)=ru+sY$. On the strip
$(s,t)\mapsto(q(s),t u_r(s))$ start with the two parallel frames
along its lower edge and extend them by radial transport. The
connection matrices satisfy $A_t=0$ and $A_s(s,0)=0$. Thus
\[
 C_{ru}(X,Y)=A_s(0,1)=\int_0^1 F_{ts}(0,t)\,dt ,
\]
where $F$ is curvature in this frame. After transport back along
the zero section each integrand belongs to $\hh$ by Ambrose--Singer.
The choice of $u_r$ matters here. At the upper edge the vertical
velocity is $Y$ for every $r$, although at height $t$ it is $tY$.
Taking $Y=0$ and $X=0$ in turn separates the two rows. Three
distinct small positive radii suffice since $(r_i^j)_{1\le i,j\le3}$
is invertible. The strips can be taken inside any prescribed open
neighbourhood of the zero section.

For the reverse inclusion we work on all of $TM$. Let $\mathfrak a$
be the algebra generated in the statement. Along a path from
$(p,0)$ use base frames parallel from
$p$, extended radially as above. The equation for transport is
$U'=-\overline C U$ with $\overline C\in\mathfrak a$. It can be
solved in the connected immersed subgroup with algebra
$\mathfrak a$ by right translation of $-\overline C$. Uniqueness
in the matrix group identifies the solutions. For a contractible
loop the final change of base frame belongs to the connected
subgroup with algebra $\mathfrak d\subseteq\mathfrak a$. Thus for
any connected open neighbourhood $\Omega$ of the zero section,
\[
 \mathfrak a\subseteq\hol_{(p,0)}(\Omega,G)
 \subseteq\hol_{(p,0)}(TM,G)\subseteq\mathfrak a .
\]
The first inclusion uses only the short strips above. The middle
one holds since every loop contractible in $\Omega$ is contractible
in $TM$, whether or not the fibres of $\Omega$ are star-shaped.
\end{proof}

\begin{example}\label{cone-cubics}
Do the cubic terms in \eqref{six} ever enlarge the algebra?
On $t+x>0$ let
\[
 h=-dt^2+dx^2+dz^2,\qquad g=e^{2x}h,\qquad w=t+x.
\]
Write $T=\partial_t$, $e=\partial_x$, $Z=\partial_z$ and
$P=\operatorname{span}\{T,Z\}$. The gradient $b=-T+e$ is parallel
for $h$. With $r=e^x$ we have $g=dr^2+r^2(-dt^2+dz^2)$, whence
$R(e,\cdot)=0$ and $R(T,Z)=-T\wedge_h Z$.

Let $\hh_{\le 2}$ be generated by $\mathfrak d$ and all the
transports of the first two columns of \eqref{six}. What these
operators have in common is that they kill $e^h$. Indeed $e$ is
parallel for $h$, $H_X=0$, and $T_X$ and $L_Y$ kill $(e,0)$.
Writing $T_X=\MM(B)$, we have $B^*u=0$. Direct multiplication gives
\[
 JT_X=\diag(0,-u\wedge Bb),\qquad
 J^2T_X=-g(u,u)\MM(Bb\otimes dw).
\]
Also $JL_Y$ kills $(e,0)$ since $N_u(e,0)$ is vertical. The fixed
vector survives transport back along every base path.

At $p=(1,0,0)$ the restriction of $R(T,Z)$ to $P$ is invertible.
Taking $X=T$ and $X=Z$ in $T_X$ and varying $u$ gives, by linear
combination, all maps from $P$ to its vertical copy, extended by zero
on $e$. For $X=Z$ the vertical block of $JT_Z$ is a nonzero scalar
multiple of $u\wedge R(Z,b)u$. Taking $u=T,T+e,Z+e$ gives a
spanning set of $\so(V)$. Brackets now supply all maps from $P$ to
$V$ and the horizontal $\so(P)$. Thus $\hh_{\le 2}$ is the whole
pointwise stabilizer algebra of $e^h$.

Take $X=Z$ and $u=T$. Then $Bb$ is a nonzero multiple of $Z$.
As $dw(e)=1$, subtracting from $J^2T_Z$ the mixed block supported
on $P$ leaves a map sending $e$ to a nonzero multiple of $Z$.
Bracketing with vertical rotations supplies all images of $e$, and the mixed
brackets give the remaining horizontal rotations. We have proved
\[
 \dim\hh_{\le 2}=10,\qquad \hh=\so(2,4),\qquad\dim\hh=15.
\]
Here either cubic family suffices. Indeed with $u=T$ the horizontal
block of $J^2L_Z$ is a nonzero multiple of $b\wedge_h R(T,Z)b$
and sends $e$ to a nonzero vector of $P$.
\end{example}

\begin{corollary}
For $w$ constant the algebra is generated by the curvature at
the zero section transported back along that section.
If $g$ is also flat, $\hh=\kk\oplus0$.
\end{corollary}
\begin{proof}
Only $\mathfrak d$, $T_X$ and $L_Y$ remain. The first comes from
\eqref{hor} by Ambrose--Singer, the second from \eqref{mix} with $Y=u$, and the
third from \eqref{ver}, up to nonzero factors. If $g$ is flat the
last two vanish and the second projection of $\mathfrak d$ is zero.
\end{proof}

\begin{corollary}\label{parnull}
When $f_1=1$ and $b$ is parallel and null, the restricted algebra
in the normalized splitting agrees with that of the Sasaki metric
on the same base.
\end{corollary}
\begin{proof}
Now $H_X=0$ and $R(X,Y)b=R(X,b)Y=0$. Hence $JL_Y=JT_X=0$,
the second identity also using $g(R(X,Z)u,u)=0$. The remaining
generators differ from those for $w=1$ only by nonzero scalar
factors at $q$.
\end{proof}

\subsection{Flat \texorpdfstring{$g$}{g} and arbitrary horizontal weight}\label{flatSec}
We keep the assumption $h(b,b)=0$. If $g$ is flat, parallel
coordinates for $D$ exhibit \eqref{def} locally as a warped product
with flat fibre. Its base metric is $h$, which may well be curved.
In fact the curvature of $h$ can account for the whole holonomy
algebra even when $w$ is nonconstant.

For a path $\gamma:p\to q$ and $X\in T_qM$ write
\[
 b_\gamma=(\tau^h_\gamma)^{-1}b(q),\qquad
 v_{\gamma,X}=(\tau^h_\gamma)^{-1}(\nabla_X b)_q,\qquad
 U=\operatorname{span}\{b_\gamma\},\quad
 W=\operatorname{span}\{v_{\gamma,X}\}.
\]
All endpoints and paths are admitted. Prepending a loop shows that
both spaces are invariant under $\Hol_p(M,h)$. Along $\gamma$,
the derivative of the gradient brought back to $p$ is just
$v_{\gamma|_{[0,t]},\dot\gamma(t)}$. Integration gives one inclusion
in the first equality below. For the other, continue $\gamma$ a
little beyond $q$ with initial velocity $X$ and take a difference
quotient in the finite-dimensional space $H$. We obtain
\begin{equation}\label{differences}
 W=\operatorname{span}\{b_\gamma-b(p)\},\qquad U=W+\R b(p).
\end{equation}
Thus $W$ is totally isotropic if and only if $U$ is. Indeed, if
$W$ is totally isotropic then
\[
 2h(b(p),b_\gamma-b(p))=-h(b_\gamma-b(p),b_\gamma-b(p))=0,
\]
so $b(p)\perp W$. These observations use no curvature assumption.

For $S'\subset H$ write $\PP(S')=\{\MM(B):B\in V\otimes(S')^\flat\}$,
where $(S')^\flat$ is its metric dual in $H^*$. The inclusion
$S'\hookrightarrow H$ induces an injection
$\Lambda^2S'\hookrightarrow\Lambda^2H\simeq\so(H)$. Only the last
identification, with the convention of Section~\ref{zeroSec}, uses
the metric. Hence $\dim\Lambda^2S'=\binom{\dim S'}2$ even when
$S'$ is degenerate.

\begin{theorem}\label{flat}
Suppose $g$ is flat and $h(\grad_h w,\grad_h w)=0$ everywhere.
For every positive horizontal weight $f_1$ we have $\N_p=U^\perp$ and
\begin{equation}\label{twoflat}
 \hh=
 \begin{cases}
 ((\kk+\Lambda^2 U)\oplus\so(V))+\PP(U),
       & U\ \text{not totally isotropic},\\
 ((\kk+\Lambda^2 U)\oplus0)+\PP(W),
       & U\ \text{totally isotropic}.
 \end{cases}
\end{equation}
The first line agrees with \eqref{formula}. In the second line
$\mathfrak n=(\Lambda^2 U\oplus0)+\PP(W)$ is an ideal of nilpotency
class at most two, with $[\mathfrak n,\mathfrak n]=\Lambda^2 W\oplus0$.
In this case
\[
 \dim\hh=\dim\kk-\dim(\kk\cap\Lambda^2U)
              +\binom{\dim U}{2}+n\dim W .
\]
\end{theorem}
\begin{proof}
The assertion about $\N_p$ is immediate from \eqref{core}. Flatness
of $D$ gives $\mathfrak d=\kk\oplus0$, since only contractible
loops enter this assertion. In \eqref{six} we are left with
$-H_X$ and $-JH_X/2$. As $u$ varies, its transport back by $D$
runs through $V$. Thus the first family spans $\PP(W)$, and the
second, on taking $g(u,u)\ne0$, gives the horizontal bivectors
$b_\gamma\wedge v_{\gamma,X}$.

At first sight we seem to need the gradient and its derivative
at the same endpoint. But two mixed operators with the same
non-null vertical vector give, by their bracket, every simple
bivector of $W$ up to a nonzero factor. We may therefore subtract
$(b_\gamma-b(p))\wedge v_{\gamma,X}$ from the bivector just obtained.
This leaves $b(p)\wedge v_{\gamma,X}$, and \eqref{differences}
now gives all of $\Lambda^2 U$.

If $U$ is not totally isotropic, take $v\in W$ with $h(v,v)\ne0$.
Bracketing mixed blocks with common covector $v^\flat$ gives
$0\oplus\so(V)$. Moreover
\[
 (b(p)\wedge v)v=h(v,v)b(p)-h(b(p),v)v .
\]
The bracket of this horizontal bivector with $\MM(Y\otimes v^\flat)$
therefore supplies $\MM(Y\otimes b(p)^\flat)$ modulo $\PP(W)$.
We have obtained $\PP(U)$. Together with the horizontal and vertical
bivectors this gives the pointwise stabilizer of $(U^\perp)^h$.
The reverse inclusion in the first line follows from \eqref{pull}
and the induced action on $\N_p^h$ as in Section~\ref{proofSec}.

If $U$ is totally isotropic, the very same bracket with $b(p)\wedge v$
vanishes. In fact $\Lambda^2 U$ kills $U$, so its elements commute
with each other and with $\PP(W)$. The vertical component of the
bracket of two elements of $\PP(W)$ vanishes and the horizontal
components span $\Lambda^2 W$. Since $\kk$ preserves $U$ and $W$,
it normalizes $\mathfrak n$. We have a Lie algebra containing all
the generators, which proves equality. Only the two horizontal
summands can overlap, giving the dimension formula.
\end{proof}

In the second line of \eqref{twoflat}, $\hh$ preserves $U^h$.
For a null line in Lorentzian geometry the corresponding stabilizer
enters the classification of B\'erard-Bergery and Ikemakhen
\cite{BBI}. For the role of invariant isotropic spaces in higher
index see Galaev and Leistner \cite{GaL}. Here the index of the
total metric is twice that of $g$, and $U^h$ may have dimension
greater than one.

When $h$ is flat as well, $\kk=0$ and the second algebra is itself
at most two-step nilpotent. For curved $h$ it can even fail to be
solvable, as we shall see in Example~\ref{boost}.

\begin{corollary}\label{irred}
Let $g$ be flat and $w$ nonconstant. In any signature, allowing
also non-null gradients, $\hh=\so(H\oplus V)$ if and only if
$U=H$. In particular this holds when $\kk$ acts irreducibly on $H$.
\end{corollary}
\begin{proof}
If $U\ne H$, the nonzero proper subspace $(U^\perp)^h$ is parallel
by \eqref{pull}. If $U=H$, use Theorem~\ref{residual} or the first
line of \eqref{twoflat}. Finally $U$ is invariant and contains
a nonzero transported gradient.
\end{proof}

\subsection{Warped products with flat fibre}
Once we have a parallel frame for the vertical bundle, the
identification of its fibres with tangent spaces of the base
plays no further part in the proof. The dimensions can even differ.

\begin{corollary}\label{warped}
Let $(B,h)$ and $(F,g_F)$ be connected pseudo-Riemannian manifolds,
with $F$ flat of dimension $m\ge1$. Suppose $w:B\to(0,\infty)$ is
smooth and $h(\grad_h w,\grad_h w)=0$ everywhere. At $(p,y)$ in
the warped product $(B\times F,h+w^2g_F)$ put $H=T_pB$, $V=T_yF$
and $\kk=\hol_p(B,h)$. Use the identification
$(X,Y)\mapsto(X,w(p)^{-1}Y)$ and form $U,W$ on $B$ as above.
Then the restricted holonomy algebra is given by \eqref{twoflat}.
If $U$ is totally isotropic the ideal and its derived algebra
are as in Theorem~\ref{flat}, and
\[
 \dim\hh=\dim\kk-\dim(\kk\cap\Lambda^2U)
              +\binom{\dim U}{2}+m\dim W .
\]
\end{corollary}
\begin{proof}
Pass to the universal covers of the factors, which leaves restricted
holonomy unchanged. On the flat fibre integrate a parallel coframe
to obtain a map $\xi$ into $V$ with $\xi(y)=0$. This is possible
because the connection is torsion free and the lifted fibre simply
connected. Its differential is the parallel identification with $V$.

Along a curve $(q(t),z(t))$ put $X=\dot q$ and
$Y=d\xi(\dot z)$. In the normalized frame the warped product
connection \cite[Ch.~7, Prop.~35]{ON} differs from the product
connection by $\MM(Y\otimes dw)$. With $u=\xi(z)$ and
$N_u=\MM(u\otimes dw)$, the change of frame $e^{-N_u}$ in
\eqref{gauge} leaves just
\[
 -H_X-\tfrac12[N_u,H_X],\qquad
 H_X=\MM(u\otimes\nabla^2w(X,\cdot)).
\]
This frame is defined on the entire lifted fibre. It gives the
upper inclusion as in Theorem~\ref{jets}. For the reverse inclusion
the strip argument uses only a coordinate ball about $y$, where
$\xi$ is invertible. The two coefficients therefore give $\PP(W)$
and the horizontal $b_\gamma\wedge v_{\gamma,X}$, while transport
in $B\times\{y\}$ gives $\kk\oplus0$. The brackets in the proof of
Theorem~\ref{flat} apply also for $m=1$, when $\so(V)=0$.
\end{proof}

In the Brinkmann setting of \cite[Section~4.2]{FO}, write
$w=e^{\sigma(x^+)}$ and let $\xi$ be the parallel null vector
dual to $dx^+$. Then $b=w'\xi$. For a flat fibre and nonconstant
$w$ we have $U=\R\xi_p$, while $W=U$ if $w''\not\equiv0$ and
$W=0$ if $w$ is affine in $x^+$. Thus the abelian mixed summand
in the former case disappears in the latter.

For generalized plane waves, Gilkey and Nik\v{c}evi\'c
\cite[Theorem~1.1 and Section~2.5]{GN} obtain nilpotent holonomy
from the triangular form of the connection. In the second line of
\eqref{twoflat} it is the ideal $\mathfrak n$ whose nilpotency
class we control. The base algebra can still act nontrivially on
this ideal.

\subsection{Examples with flat \texorpdfstring{$g$}{g}}
The next three examples have $f_1=1$. Thus $H$ and $V$ coincide
as metric spaces and $F_p=U^\perp$ in the notation of Section~\ref{cases}.
\begin{example}\label{angular}
On $\R^3$ with $g=-dt^2+dx^2+dy^2$, take $r=(x^2+y^2)^{1/2}$
and $w=t+r$ on $r>0$, $t+r>0$. The vector
$b=-\partial_t+(x\partial_x+y\partial_y)/r$ is null everywhere.
The Hessian images are the angular lines and span the spatial plane.
Thus $U=E$ and $\hh=\so(2,4)$ by Theorem~\ref{flat}. In particular,
a null gradient everywhere is compatible with full restricted holonomy.
\end{example}

\begin{example}\label{plane}
On $\R^4$ with $g=2\,du_1\,dv_1+2\,du_2\,dv_2$ let
$w=1+u_1^2+u_2^2$. Then $U=W=\operatorname{span}
\{\partial_{v_1},\partial_{v_2}\}$. The algebra has dimension nine
and its derived algebra is a line. If instead $w=u_1+u_2^2$ on
$u_1>0$, $U$ is unchanged but $W=\R\partial_{v_2}$. The algebra
is now abelian of dimension five. Its horizontal line comes from
the quadratic term in \eqref{six}.
\end{example}

\begin{example}
On a flat domain with $g=2\,du\,dv+\sum_{i=3}^n\varepsilon_i dx_i^2$
let $w=w(u)>0$ be nonconstant. Then $U=\R\partial_v$. If $w$ is
affine, $W=0$ and the total metric is flat. Otherwise $W=U$ and
$\hh=\{\mathcal M(Y\otimes du):Y\in E\}$ is abelian of dimension $n$.
Thus $w=u$ and $w=e^u$ on $u>0$ have the same $F_p$ and different
restricted holonomy algebras.

For a nonconstant affine $w$, a change of null coordinates reduces
the nontrivial factor locally to $2\,du\,dv+u^2g_V$, with $g_V$
flat. This is also the flat-fibre case of the cone calculation of
Alekseevsky, Cort\'es and Leistner
\cite[Proposition~4.2 and Theorem~4.3]{ACL}. For general $w(u)$,
write $y$ for the fibre coordinate and set
$Y=w(u)y$ and $\tilde v=v-\frac{w'}{2w}g_V(Y,Y)$. The same factor
becomes
\[
 2\,du\,d\tilde v+g_V(dY,dY)
      +\frac{w''}{w}g_V(Y,Y)\,du^2 .
\]
This gives a direct explanation of the distinction above.
Where $w''\ne0$ the transverse Hessian of the last coefficient
has full rank. Compare the Lorentzian pp-wave calculation in
Globke and Leistner \cite[Section~3]{GL}. Here the transverse
metric $g_V$ may itself be indefinite.
\end{example}

\begin{example}\label{three}
Keep $g=2\,dx\,dy+dz^2$ and $w=e^x$ on $z>0$. Write $X=\partial_x$,
$Y=\partial_y$ and $Z=\partial_z$. For $h=e^{\lambda x}g$,
$\lambda>0$, the conformal change formula gives
\[
 \nabla_A B-D_A B=\tfrac{\lambda}{2}
 \{dx(A)B+dx(B)A-g(A,B)Y\}.
\]
Thus $Y$ is parallel and $R^h(X,Z)X=-\lambda^2 Z/4$. The nonzero
algebra $\kk$ fixes $Y$, whose pointwise stabilizer in $\so(1,2)$
is the line $\R(Y\wedge Z)$. Hence $\dim\kk=1$ for every $\lambda>0$.
On the other hand
\[
 b=e^{(1-\lambda)x}Y,\qquad \nabla b=(1-\lambda)\,dx\otimes b .
\]
For $\lambda=1$ all six operators in \eqref{six} vanish and only
$\kk\oplus0$ remains. For every other $\lambda>0$, $W=U=\R Y$.
The three mixed directions in $\PP(U)$ commute with one another and
with $\kk\oplus0$. The algebra is abelian of dimension four.

Take now $h=z^{-2}g$. Here $b=z^2e^xY$ and
$\nabla_X b=Y+Z$ at $(0,0,1)$. Already this one derivative has
positive square. The conformal change formula gives
$R^h(A,B)=-A\wedge_h B$, so $\kk=\so(1,2)$ and $U=H$.
We obtain $\hh=\so(2,4)$ of dimension fifteen.
\end{example}

\begin{example}\label{boost}
The distinction between $\hh$ and $\mathfrak n$ is essential even
for a nonconstant weight. On $r>0$, $t+r>0$, in dimension $n\ge4$,
let
\[
 g=-dt^2+dr^2+r^2g_{S^{n-2}},\qquad w=t+r .
\]
For $h=g$ the gradients $-\partial_t+\partial_r$ span the whole
Minkowski space in Cartesian coordinates, so the holonomy is full.
With $h=r^{-2}g$ the base becomes a product of a Lorentz surface of
curvature $-1$ and a round sphere. Now $b=r^2(-\partial_t+\partial_r)$
lies in a parallel null line of the first factor. In fact
$\nabla b=r^{-1}(dt+dr)\otimes b$, so $W=U=\R b(p)$. Consequently
\[
 \hh\simeq\big(\so(1,1)\ltimes\R^n\big)\oplus\so(n-2).
\]
Indeed $\PP(U)$ is abelian and a generator of $\so(1,1)$ acts on
it by a nonzero scalar, whereas the sphere algebra acts trivially.
Thus $\hh$ is not nilpotent for $n=4$ and is not even solvable for
$n\ge5$. In all dimensions the ideal $\mathfrak n$ is abelian.
\end{example}

\section{The mixed kernel and full holonomy}\label{curved}
\subsection{The common kernel for arbitrary \texorpdfstring{$g$}{g}}
We first determine what the mixed operators fail to detect. Retain
$h(b,b)=0$ and the spaces $U,W$ of Section~\ref{flatSec}. Put
\[
 \mathcal C_p=\bigcap_{\gamma:p\to q}(\tau^h_\gamma)^{-1}
   \{Z\in T_qM:R_q(X,Z)=0\ \text{for all }X\in T_qM\}.
\]
Thus $\N_p=\mathcal C_p\cap U^\perp$. As in Section~\ref{proofSec},
write $\mathcal B=\{B:H\to V:\MM(B)\in\hh\}$ and let $N$ be
the common kernel of its elements.
In Example~\ref{cone-cubics} the first two columns of
\eqref{six} missed a horizontal direction which the cubic terms
detected. We now ask which directions remain undetected even when
all mixed operators are taken into account.

\begin{theorem}\label{kernel}
For an everywhere null gradient and arbitrary $g$,
\begin{equation}\label{exception}
 N=
 \begin{cases}
 \mathcal C_p\cap W^\perp,
    & U\subseteq\mathcal C_p\ \text{and } U\ \text{totally isotropic},\\
 \N_p,& \text{otherwise}.
 \end{cases}
\end{equation}
In the first case $N$ strictly contains $\N_p$ if and only if
$b(p)\notin W+\mathcal C_p^\perp$. Then $dw_p$ induces an
isomorphism $N/\N_p\simeq\R$.
\end{theorem}
\begin{proof}
The bound of one dimension follows before we leave the zero
section. Write $N(q)$ for the common kernel at $q$, so that
$N(p)=N$, and put $E_0=\mathcal C_p\cap W^\perp$. We have
\begin{equation}\label{sandwich}
 \N_p\subseteq N\subseteq E_0,\qquad
 \N_p=E_0\cap b(p)^\perp .
\end{equation}
The first inclusion follows from \eqref{pull}. For the second,
let $Z\in N$ and carry it along any path $\gamma:p\to q$.
Put $Z_q=\tau^h_\gamma Z$. By \eqref{conj} and \eqref{mix},
$S(X,Z_q)Y+\tfrac12R(X,Z_q)Y=0$ for every $Y$. Taking the
skew-adjoint part in $Y$ gives $R(X,Z_q)=0$, so $Z\in\mathcal C_p$.
The scalar term now gives $h(\nabla_X b,Z_q)=0$ for every $X$.
Bringing these derivatives back to $p$ puts $Z$ in $W^\perp$.
Finally $U=W+\R b(p)$ gives the last equality in \eqref{sandwich},
and $b_\gamma-b(p)\in W$ gives $dw_q(Z_q)=dw_p(Z)$.
Everything now depends on whether this constant can be nonzero.

To follow the kernel along a fibre we first check that $N^h$
extends to a parallel subbundle. Reflection in the zero section
is an isometry. Conjugation by $\diag(I,-I)$ preserves $\hh$, so both
the diagonal and the mixed parts of each element belong to $\hh$.
The mixed parts kill $N^h$. If $\diag(A,C)\in\hh$, then
$CB-BA\in\mathcal B$ for every $B\in\mathcal B$, whence $AN\subseteq N$.
Thus restricted holonomy preserves $N^h$. Transport along the
zero section conjugates the holonomy algebras at its endpoints
and respects the two summands by \eqref{transport}. Consequently
$\tau^h_\gamma N=N(q)$ for every path.
For loops this gives invariance under the group $\mathcal H_p$
of paired transports. By Corollary~\ref{full}, $N^h$ is invariant
under full holonomy and hence has the required parallel extension.

At $(q,u)$ this subbundle is the image of $N(q)\oplus0$ by radial
transport. For $Z_q\in N(q)$ write $\lambda=dw_q(Z_q)$ and
$s=g_q(u,u)$. Since $N_u^3=0$, this transport is given by
\begin{equation}\label{radialkernel}
 P_u(Z_q,0)=e^{-N_u}(Z_q,0)
    =\big(Z_q-\tfrac12s\lambda b(q),-\lambda u\big).
\end{equation}
Suppose now that $Z\in N$ satisfies $dw_p(Z)\ne0$. Along any
path from $p$ to $q$ take $Z_q=\tau^h_\gamma Z$, so $\lambda=dw_p(Z)$.
Continue this path with velocity $X$, keeping $u$ parallel for $D$ and $Z_q$ parallel for
$\nabla$. Both $s$ and $\lambda$ stay constant. Write
$T_X=\MM(B)$, where $B Z'=-wR(X,Z')u/2$. As $BZ_q=0$ and
$B^*u=0$, differentiating \eqref{radialkernel} by \eqref{conn}
gives
\begin{equation}\label{radialderivative}
 \D_{X^h}\big(P_u(Z_q,0)\big)
      =-\tfrac12s\lambda\,(\nabla_X b,Bb).
\end{equation}
The derivative belongs to the same parallel subbundle. Its
vertical component must therefore be a multiple of $u$ by
\eqref{radialkernel}, yet $Bb$ is orthogonal to $u$. Take $s\ne0$.
Then $Bb=0$, and a vector in \eqref{radialkernel} with zero vertical
component has horizontal component in $N(q)$. Hence
$\nabla_X b\in N(q)$.

The non-null $u$ span $T_qM$, so $R(X,b(q))=0$ for every $X$.
Bringing the derivatives back to $p$ gives
$W\subseteq N\subseteq W^\perp$, and $U$ is totally isotropic by
\eqref{differences}. Finally $b(q)-\tau^h_\gamma b(p)$ lies in
$\tau^h_\gamma W$, hence in the curvature nullity at $q$. Since
$b(q)$ itself lies there, $b(p)\in\mathcal C_p$ and
$U\subseteq\mathcal C_p$. This proves that a strict inclusion
$\N_p\subsetneq N$ requires both conditions in the first line
of \eqref{exception}.

Conversely suppose $U\subseteq\mathcal C_p$ is totally isotropic.
The spaces $U,W,\mathcal C_p$ are invariant under all base loops
for $\nabla$, so their translates and those of $E_0$ are
well defined. Denote the latter by $E_0(q)$. We claim that
\[
 (q,u)\longmapsto P_u(E_0(q)\oplus0)
\]
is parallel. Along a horizontal curve choose a $\nabla$-parallel
frame of $E_0(q)$. For each frame vector \eqref{radialderivative}
still holds, since $BZ_q=0$ and $dw_q(Z_q)$ is constant by
\eqref{differences}. Now $Bb=0$ and
$\nabla_X b\in\tau^h_\gamma W\subseteq E_0(q)\cap b(q)^\perp$,
so the derivative belongs to the indicated subspace. Along a
fibre, $[N_u,N_Y]=0$ gives $\partial_Y P_u=-N_Y P_u$ in the
original fibre coordinate. This cancels the $N_Y$ term of the
connection. The remaining $L_Y$ kills both $Z_q$ and $b(q)$ by
curvature symmetry. This proves the claim.

At $(p,0)$ every mixed element must therefore kill $E_0^h$, so
$E_0\subseteq N$. Equality follows from \eqref{sandwich}. The
functional $dw_p$ is nonzero on $E_0$ precisely when
$b(p)\notin E_0^\perp=W+\mathcal C_p^\perp$. Its kernel there is
$\N_p$. Normalizing any vector in $E_0$ on which it is nonzero
gives the formulation in the introduction, since
$h(b_\gamma-b(p),Z)=0$ for every $Z\in E_0$.
\end{proof}

Proposition~\ref{deficit} below realizes this extra dimension
with both metrics curved.

\subsection{Which maps on the quotient occur?}
Every $B\in\mathcal B$ induces a map from $H/N$ to $V$. Do we
obtain all such maps? For constant $w$ a product of two round
two-spheres with $h=g$ already gives a negative answer. We have
$N=0$, but the Sasaki metric is a product and the mixed blocks
respect the factors. For nonconstant $w$ on the same Riemannian
base, Theorem~\ref{residual} gives every mixed block.

With a null gradient we can sometimes recover all the mixed blocks
allowed by the kernel by choosing $X$ so that $T_X$ vanishes
separately in \eqref{six}. Write
\[
 W_0=\operatorname{span}\{v_{\gamma,X}:\gamma:p\to q,\quad
                   R_q(X,Z)=0\ \text{for all }Z\in T_qM\}.
\]
No regularity of the nullity distribution is required.

\begin{proposition}\label{nullity}
Suppose $h(b,b)=0$ everywhere. If $W_0$ is not totally isotropic,
all the conclusions of Theorem~\ref{residual} hold.
\end{proposition}
\begin{proof}
Since $W_0\subseteq U$, Theorem~\ref{kernel} gives $N=\N_p$.
For every path and direction defining $W_0$, $T_X=0$ and the
first entry of \eqref{six} supplies $-H_X$. Varying $u$ thus gives
$\PP(W_0)\subseteq\hh$. Choose $v\in W_0$ of nonzero square. The mixed blocks with covector
$v^\flat$ give every vertical rotation by taking brackets. In the
double commutator of Section~\ref{proofSec} we can now use
$v^\flat$ in place of $a$ and $h(v,v)$ in place of $c$. It gives
$\mathcal B=V\otimes N^0$. The proof from \eqref{lower} onwards
applies without change.
\end{proof}

Can we replace the hypothesis on $W_0$ by $W_0\ne0$? The second
weight in Example~\ref{plane} is useful here. On its flat domain
every map on the quotient occurs. We keep this weight and take
the product with a sphere.

\begin{proposition}\label{deficit}
Let $M=\{u_1>0\}\times S^2$, where the first factor is the
half-space in $\R^4$ with coordinates $(u_1,v_1,u_2,v_2)$. Put
\[
 h=g=2\,du_1\,dv_1+2\,du_2\,dv_2+g_{S^2},\qquad w=u_1+u_2^2 ,
\]
where $g_{S^2}$ is the unit round metric. Denote the tangent
spaces of the two factors at $p$ by $F$ and $P$, respectively,
and identify $H$ and $V$ with $F\oplus P$. Then
\[
 W_0=W=\R\partial_{v_2},\qquad
 \N_p=U=\operatorname{span}\{\partial_{v_1},\partial_{v_2}\},
 \qquad N=U\oplus\R\partial_{u_1}.
\]
The mixed blocks are exactly
\begin{equation}\label{restrictedblocks}
 \boxed{\mathcal B=\{Y\otimes du_2:Y\in V\}\oplus\End(P)},
\end{equation}
where each endomorphism of $P$ is extended by zero on $F$.
In particular $\dim\mathcal B=10$, whereas
$\dim\operatorname{Hom}(H/N,V)=18$.
\end{proposition}
\begin{proof}
We have $b=\partial_{v_1}+2u_2\partial_{v_2}$ and
$\nabla_X b=2\,du_2(X)\partial_{v_2}$. Since the curvature nullity
is the parallel flat factor $F$, we may take $X=\partial_{u_2}$
in the definition of $W_0$. This gives the stated spaces $W_0,W,U$.
Now $U$ is totally isotropic and lies in $\mathcal C_p=F$.
Theorem~\ref{kernel} gives $N=F\cap\ker du_2$ and
$\N_p=F\cap U^\perp=U$. In particular $\partial_{u_1}\in N$
although $dw(\partial_{u_1})=1$.

The quotient still contains the two spherical directions. To see
where a mixed block can send them, consider the subbundle
\[
 \mathcal D=U^h\oplus F^o
\]
over $TM$, using the parallel translates of $U$ and $F$ on the
base. The first summand is parallel by \eqref{pull}. For a local
field $Y$ in $F$, \eqref{conn} gives
\[
 \D_{X^h}Y^o=(D_XY)^o,\qquad
 \D_{X^o}Y^o=-w^{-1}g(X,Y)b^h .
\]
Thus $\mathcal D$ is parallel. Applying $\MM(B)$ to its vertical
summand at $(p,0)$ gives $B^*F\subseteq U$. Hence
$g(BZ,Y)=h(Z,B^*Y)=0$ for $Z\in P$ and $Y\in F$, so $B(P)\subseteq P$.
As $B$ kills $N$, this proves one inclusion in \eqref{restrictedblocks}.

For the converse take $X=\partial_{u_2}$ in \eqref{mix}. We get
$B_{X,Y}=(2/w)Y\otimes du_2$ for every $Y\in V$. If $X,Y\in P$,
the Hessian term vanishes and $2B_{X,Y}Z=R(X,Z)Y$. Choose an
orthonormal basis $e_1,e_2$ of $P$ and put $J=R(e_1,e_2)|_P$.
Then $J$ is invertible and
\[
 2B_{e_1,Y}Z=g(Z,e_2)JY,\qquad
 2B_{e_2,Y}Z=-g(Z,e_1)JY .
\]
Varying $Y\in P$ gives the two columns independently. This
accounts for all four dimensions of $\End(P)$ and proves the
reverse inclusion.
\end{proof}

The eight missing directions are precisely the maps from $P$ to
the vertical copy of $F$. On a product with the same sphere a
different choice of the flat factor and the weight gives the
opposite conclusion.

\begin{example}\label{product}
On the product of the domain in Example~\ref{angular} with the
round two-sphere take $h=g=-dt^2+dx^2+dy^2+g_{S^2}$ and $w=t+r$.
Angular directions are in the curvature nullity and differentiate
$b$ into nonzero spacelike vectors. The sphere contributes no
nullity and the gradients span the flat factor. Hence $\N_p=0$
and $\hh=\so(2,8)$. If we adjoin a further flat spacelike coordinate
$s$ and keep $w$ unchanged, then $\N_p=\R\partial_s$ and the
algebra is exactly the pointwise stabilizer of $\partial_s^h$.
\end{example}

\subsection{Full horizontal holonomy}
There is a different reason why full holonomy can occur when the
curvature nullity is zero. A single nonzero horizontal rotation
may bring in every horizontal rotation, even though transport along
the zero section couples the two connections.

\begin{theorem}\label{simple}
Let $n\ge3$ and suppose $\kk=\so(H)$ is simple as a real Lie
algebra. Then $\hh=\so(H\oplus V)$ for every nonconstant $w$.
\end{theorem}
\begin{proof}
Since the standard representation of $\so(H)$ is irreducible,
Corollary~\ref{reduc} settles the case of a non-null gradient somewhere,
and Corollary~\ref{irred} settles the case of flat $g$.
Suppose then that $h(b,b)=0$ everywhere and $R\not\equiv0$.

Consider $\mathfrak a=\{A\in\so(H):\diag(A,0)\in\hh\}$. By
\eqref{ver} and transport along the zero section, $\mathfrak a\ne0$.
The first projection of $\mathfrak d$ is $\kk$. Given $K\in\kk$,
choose $C$ such that $\diag(K,C)\in\mathfrak d$. For $A\in\mathfrak a$,
\[
 [\diag(K,C),\diag(A,0)]=\diag([K,A],0).
\]
Thus $\mathfrak a$ is an ideal of $\so(H)$, and simplicity gives
$\mathfrak a=\so(H)$.

It follows that $\mathcal B$ is closed under right multiplication
by every skew endomorphism of $H$, hence by every endomorphism.
In a pseudo-orthonormal basis the products
$(e_i\wedge e_j)(e_j\wedge e_k)$ for distinct $i,j,k$ give the
off-diagonal matrix units up to sign, and products of these give
the diagonal ones.

It remains to see which vertical vectors occur. The Hessian of
$w$ cannot vanish identically, for otherwise $b$ would be a
nonzero parallel vector field. Choose $q,X,Z$ with $S(X,Z)\ne0$.
Transport along one path from $p$ to $q$ identifies the mixed
spaces by \eqref{conj}. We may therefore work at $q$, where the
same stability under right multiplication holds. For $Y\in V_q$
and $\alpha\in H_q^*$ both terms on the left below are mixed
blocks. By \eqref{mix},
\[
 B_{X,Y}\circ(Z\otimes\alpha)+B_{Z,Y}\circ(X\otimes\alpha)
       =2S(X,Z)\,Y\otimes\alpha .
\]
The curvature terms cancel by skew symmetry in $X,Z$. We have
obtained every rank-one map at $q$, hence also at $p$. Their
mixed brackets give both orthogonal algebras.
\end{proof}

In particular Theorem~\ref{simple} applies in Lorentzian signature
in every dimension $n\ge3$ when $\kk=\so(1,n-1)$. On the half-space
of Example~\ref{three} take $g=h=z^{-2}(2\,dx\,dy+dz^2)$ and
$w=e^x$. Now $W_0=0$ since $g$ has constant curvature $-1$, yet
$\hh=\so(2,4)$. Here even the curvature in
\eqref{ver} supplies all horizontal rotations.

\section{Conclusion}\label{conclusion}
On the half-space of the introduction the first radial derivative
recovers all the missing mixed directions. In Example~\ref{cone-cubics}
even the quadratic terms leave $\partial_x^h$ fixed. Keep
$h=-dt^2+dx^2+dz^2$ and $w=t+x$ in that example and change only
the metric defining the horizontal lift. For $g=h$ the gradient is
parallel and null, so $W=0$ and Theorem~\ref{flat} gives $\hh=0$.
For $g=e^{2x}h$ the same gradient is still parallel for $h$, yet
the cubic terms bring in the last direction and $\hh=\so(2,4)$.

Theorem~\ref{kernel} tells us exactly when the common kernel
contains a direction transverse to a level of $w$. What happens
after we divide out this kernel? In Proposition~\ref{deficit} we
lose $\partial_{u_1}$, but we can send $\partial_{u_2}$ to any
vertical vector. Each spherical direction, on the other hand,
must stay in the vertical copy of the sphere's tangent plane.
For flat $g$ there is no such restriction. It remains to determine
for which curved $g$ and nonconstant $w$ with null gradient every
map from $H/N$ to $V$ occurs.

\clearpage
\begin{center}\textsc{Statements and Declarations}\end{center}

\noindent\textbf{Funding.} This research received no specific grant from
any funding agency in the public, commercial, or not-for-profit sectors.

\noindent\textbf{Competing interests.} The authors have no competing
interests, financial or non-financial, to declare that are relevant to
the content of this article.

\noindent\textbf{Data availability.} Data sharing is not applicable to
this article, as no datasets were generated or analysed during the
current study.

\noindent\textbf{Author contributions.} All authors contributed equally
to the conception of the problem, the proofs and the writing of the
manuscript.

\end{document}